\documentclass[preprint,11pt,number]{elsarticle}
\usepackage[a4paper,textwidth=158mm,textheight=245mm,centering,footskip=30pt]{geometry}
\usepackage{lmodern}
\usepackage{amsmath,amssymb,booktabs}

\usepackage{amsthm}
\usepackage{microtype}
\usepackage[hidelinks]{hyperref}
\hypersetup{pdfauthor={Yueming Zhong},
  pdftitle={Coefficientwise inequalities for Schur specializations and rational q-Catalan numbers},
  pdfsubject={Algebraic combinatorics},
  pdfkeywords={Schur functions, principal specialization, rational q-Catalan numbers, shuffle theorem}}
\journal{Journal of Combinatorial Theory, Series A}
\newtheorem{thm}{Theorem}[section]
\newtheorem{prop}[thm]{Proposition}
\newtheorem{lem}[thm]{Lemma}
\newtheorem{cor}[thm]{Corollary}
\theoremstyle{remark}
\newtheorem{ex}[thm]{Example}
\numberwithin{equation}{section}
\newcommand{\NN}{\mathbb Z_{\geq 0}}
\newcommand{\CC}{\mathbb C}
\newcommand{\Sa}{\mathfrak S_a}
\newcommand{\slie}{\mathfrak{sl}_2}
\newcommand{\PS}{\mathcal P}
\newcommand{\FF}{\mathcal F}
\newcommand{\qbin}[2]{\genfrac{[}{]}{0pt}{}{#1}{#2}_{\!q}}
\newcommand{\ceil}[1]{\left\lceil #1\right\rceil}
\newcommand{\floor}[1]{\left\lfloor #1\right\rfloor}
\DeclareMathOperator{\ch}{ch}
\DeclareMathOperator{\Sym}{Sym}
\DeclareMathOperator{\End}{End}
\DeclareMathOperator{\tr}{tr}
\DeclareMathOperator{\Cat}{Cat}
\DeclareMathOperator{\dinv}{dinv}
\DeclareMathOperator{\area}{area}
\newcommand{\arxiv}[1]{\mbox{\href{https://arxiv.org/abs/#1}{arXiv:#1}}}
\allowdisplaybreaks[1]
\theoremstyle{plain}
\newtheorem*{mixedintro}{Theorem~\ref{th:shuffle}}
\newcommand{\doiurl}[1]{\href{https://doi.org/#1}{\nolinkurl{https://doi.org/#1}}}
\begin{document}
\begin{frontmatter}
\title{Coefficientwise inequalities for Schur specializations\\
and rational $q$-Catalan numbers}
\author{Yueming Zhong\corref{cor}}
\ead{zhongyueming107@gmail.com}
\cortext[cor]{Corresponding author.}
\address{Key Laboratory of Engineering Modeling and Statistical Computation of Hainan Province,\\
 School of Mathematics and Statistics, Hainan University, Haikou 570228, P.R. China}

\begin{abstract}
\small
Let $s_\lambda$ be the Schur function indexed by a partition $\lambda$
of $a\geq 2$. For each positive integer $t$, set
$P_{\lambda,t}(q)=s_\lambda(1,q,\ldots,q^{t-1})/(1+q+\cdots+q^{t-1})$.
Let $b<c$ be positive integers both coprime to $a$, and put
$\Delta=(a-1)(c-b)$. We prove that $P_{\lambda,c}(q)-q^sP_{\lambda,b}(q)$
has nonnegative coefficients for every even integer $s\in[0,\Delta]$.
For a single row, the case $s=0$ settles Armstrong's monotonicity
conjecture for rational $q$-Catalan numbers.

If $\lambda$ is nonrectangular, the inequality holds for every integer
$s\in[0,\Delta]$. For a rectangle with at most $b$ rows, the shifts $1$
and $\Delta-1$ fail. We show that these are the only exceptions if
both sides of the rectangle have length at least three or if $a\geq 3$
and $c-b\geq 3$. Our proof uses words with marked zeros and a degree-one
injection constructed from the branching rule for the symmetric group.

We also prove a Schur-positive inequality for Bergeron's rectangular
Catalan symmetric functions without any coprimality assumption.
We extend Bergeron's proposed inclusion by allowing each square added
to the upper lattice path to contribute a shift in either grading.
At coprime endpoints, a specialization recovers all the even-shift
inequalities above.
\end{abstract}

\end{frontmatter}

\section{Introduction}

For positive integers $a$ and $t$ with $\gcd(a,t)=1$, the rational
$q$-Catalan number is
\[
 \Cat(a,t)_q=\frac{1}{[a+t]_q}\qbin{a+t}{a},
 \qquad [t]_q=1+q+\cdots+q^{t-1}.
\]
Armstrong \cite[Conjecture~1.1]{Arm} asked whether, for fixed $a$,
each coefficient of $\Cat(a,t)_q$ increases weakly as $t$ runs
through the positive integers coprime to $a$. He proved this for
$a\le20$, with no upper bound on $t$. The single-row Schur function
suggests a more general comparison, since
\[
 \Cat(a,t)_q=\frac{1}{[t]_q}\qbin{a+t-1}{a}
             =\frac{s_{(a)}(1,q,\ldots,q^{t-1})}{[t]_q}.
\]

For a partition $\lambda\vdash a$, put
\[
 X_t=(1,q,\ldots,q^{t-1}),\qquad
 P_{\lambda,t}(q)=\frac{s_\lambda(X_t)}{[t]_q},\qquad
 D_t=(a-1)(t-1).
\]
When $\gcd(a,t)=1$, the quotient belongs to $\NN[q]$ and satisfies
$q^{D_t}P_{\lambda,t}(q^{-1})=P_{\lambda,t}(q)$
(Lemma~\ref{lem:fixed}). Thus $D_t/2$ is a center of symmetry,
although $D_t$ need not be the degree.

Reiner and Stanton \cite{RS} compared centered Schur specializations
for two shapes on the same alphabet. We fix the shape and vary the
alphabet size. For $b<c$, how far can we shift the coefficients of
$P_{\lambda,b}$ and still bound them by those of $P_{\lambda,c}$?
When $b$ and $c$ are both coprime to $a$ and $P_{\lambda,b}\ne0$,
a shift of one already distinguishes
rectangles from all other shapes. We call $\lambda$ a rectangle if all its
positive parts are equal, so rows and columns are rectangles.

\begin{thm}\label{th:main}
Let $a\ge2$, $\lambda\vdash a$, and $1\le b<c$ with
$\gcd(a,b)=\gcd(a,c)=1$. Set $\Delta=(a-1)(c-b)$.
\begin{enumerate}
\item For every even integer $s\in[0,\Delta]$,
\begin{equation}\label{eq:shift}
              P_{\lambda,c}-q^s P_{\lambda,b}\in\NN[q].
\end{equation}
\item If $\lambda$ is not a rectangle, \eqref{eq:shift} holds for
every integer $s\in[0,\Delta]$.
\item If $\ell(\lambda)\le b$, no integer outside $[0,\Delta]$
satisfies \eqref{eq:shift}. In this case every rectangle fails
\eqref{eq:shift} at $s=1$ and $s=\Delta-1$.
\end{enumerate}
\end{thm}

If $\ell(\lambda)>b$, then $P_{\lambda,b}=0$ and every integer shift
works. For $a=1$ the quotient is identically one. Taking $\lambda=(a)$
and $s=0$ proves Armstrong's conjecture for all $a$.
Theorem~\ref{th:rect} determines the remaining odd shifts for two
families of rectangles.

For a second alphabet $Y$, let $X_tY$ consist of the products $q^j y$
with $0\le j<t$ and $y\in Y$. The Cauchy identity gives
\begin{equation}\label{eq:cauchy}
 \PS_t(Y)=\frac{h_a[X_tY]}{[t]_q}
         =\sum_{\lambda\vdash a}P_{\lambda,t}(q)s_\lambda(Y).
\end{equation}
Here and below $a$ is fixed. For even $s$ in $[0,\Delta]$,
$\PS_c-q^s\PS_b$ is Schur positive over $\NN[q]$. For odd $s$
in the same interval, this holds after deleting the rectangular
terms. We follow Macdonald \cite{Mac} for symmetric functions and
Frobenius characteristics.

\subsection{Comparison at consecutive alphabet sizes}
At an intermediate alphabet size $t$, $[t]_q$ need not divide $s_\lambda(X_t)$. We work in $\mathbb Z[[q]]$
and write $p_t(d)=[q^d]P_{\lambda,t}$ for fixed $\lambda$, with
$p_t(d)=0$ for $d<0$. Define
\begin{equation}\label{eq:limits}
 N_t=\ceil{\frac{a(t-1)}{2}}+1,\qquad
 M_t=\min\left\{\ceil{\frac{at}{2}},\,N_t+t+1\right\}.
\end{equation}

\begin{thm}\label{th:local}
Let $a\ge2$, $\lambda\vdash a$ and $t\ge1$. No coprimality
condition is imposed.
\begin{enumerate}
\item For $0\le d\le N_t$, one has $p_{t+1}(d)\ge p_t(d)$.
\item If $\lambda$ is not a rectangle, then
$p_{t+1}(d)\ge p_t(d-1)$ for $0\le d\le M_t$.
\end{enumerate}
\end{thm}

For instance, $P_{(1,1),2}=q/(1+q)$ and $P_{(1,1),3}=q$.
At $d=3=N_2+1$ the first inequality fails. In particular,
one cannot iterate a comparison of entire series through arbitrary
intermediate alphabet sizes.

At each coprime endpoint, the even and odd coefficients form
separate unimodal sequences. In Section~\ref{sec:parity} we use
their common center of symmetry to reduce Theorem~\ref{th:main}
to Theorem~\ref{th:local}. We also give a short direct argument
for a single row. Section~\ref{sec:words} proves the unshifted
comparison by marking zeros in words. For the unit shift we use
the branching rule. The restriction of $S^\lambda$ to
$\mathfrak S_{a-1}$ admits a nonzero proper equivariant projection
precisely when $\lambda$ has more than one removable corner.
In Section~\ref{sec:matrix} we use this projection to construct a
degree-one injection. Section~\ref{sec:rect} treats rectangles by
means of cubic maps, and Section~\ref{sec:apps} applies the results
to hooks and rational Schr\"oder polynomials.

\subsection{Mixed shifts in two gradings}
Our second main result concerns Bergeron's rectangular Catalan
symmetric functions $e_{m,a}$ \cite[\S3]{Ber}. We write
$\mathcal E_{m,a}(Y;q,v)$ for this family, using $v$ for the second
grading. For $d=\gcd(m,a)$ the seed is the elementary symmetric
function $e_d$ and the primitive direction is $(m/d,a/d)$.
Section~\ref{sec:shuffle} gives the precise operator conventions.
Put
\[
 \delta_m=\sum_{i=1}^{m-1}\floor{\frac{ai}{m}}
         =\frac{(a-1)(m-1)+\gcd(a,m)-1}{2}.
\]

\begin{mixedintro}
Let $a\ge2$ and $1\le b<c$ be integers, and put $R=\delta_c-\delta_b$.
For every integer $0\le j\le R$, the difference
\[
 \mathcal E_{c,a}(Y;q,v)-q^j v^{R-j}\mathcal E_{b,a}(Y;q,v)
\]
has Schur coefficients in $\NN[q,v]$. No coprimality condition is required.
\end{mixedintro}

The case $c=b+1$ and $j=R$ is the inclusion proposed by Bergeron
\cite[(14)]{Ber}. We prove the theorem by varying the line in the
shuffle theorem of Blasiak, Haiman, Morse, Pun and Seelinger
\cite{BHMPS}. Each additional square permits a shift by either $q$
or $v$. When $\gcd(a,b)=\gcd(a,c)=1$, we have $R=\Delta/2$.
Setting $v=q^{-1}$ and using the specialization of Garsia, Leven,
Wallach and Xin \cite{GLWX} gives the shifts $s=2j$ in
Theorem~\ref{th:main}(1).

\section{The reduction to low degrees}\label{sec:parity}

\subsection{Symmetry and unimodality in each parity class}
The nonnegativity of the coprime quotient goes back to Haiman
\cite[\S2.5]{Haiman}. For the character formula see Berest, Etingof
and Ginzburg \cite[Theorems 1.2 and 1.6]{BEG} and Ito and Okada
\cite[Proposition 3.4 and \S7.3]{IO}. The next lemma is the
type $A$ case of Stucky's result on generalized Kirkman polynomials
\cite[Theorem 3.3.1]{Thesis}, with exterior degree one and
$M=S^\lambda$. We include the character calculation to specify the
center of symmetry.

\begin{lem}\label{lem:fixed}
Suppose $\gcd(a,t)=1$. Then $D_t$ is even,
$P_{\lambda,t}\in\NN[q]$, and
\[
 p_t(i)=p_t(D_t-i)\quad(i\in\mathbb Z),\qquad
 p_t(i)\le p_t(i+2)\quad(0\le i<i+2\le D_t/2).
\]
\end{lem}
\begin{proof}
At least one of $a,t$ is odd, so $D_t$ is even. By Gorsky, Oblomkov, Rasmussen and
Shende \cite[arXiv version, \S\S2.2.3, 2.3--2.4 and Theorem 3.6, (11)]{GORS}, the multiplicity
space of the Specht module $S^\lambda$ in the finite-dimensional
module $L_{t/a}$ carries a commuting $\slie$-action with character
\[
 \frac{s_\lambda(q^{(1-t)/2},q^{(3-t)/2},\ldots,q^{(t-1)/2})}
      {q^{(1-t)/2}[t]_q}
     =q^{-D_t/2}P_{\lambda,t}(q).
\]
The denominator on the left is the symmetric $q$-integer used
in that paper. Each irreducible contributes
$q^{-m}+q^{-m+2}+\cdots+q^m$ for some $m\ge0$.
After shifting by $D_t/2$ we get a nonnegative Laurent polynomial
symmetric about $D_t/2$. The defining quotient is regular at $q=0$,
so no negative powers occur. Each string is symmetric and has no gaps within its parity class. Summing the strings proves both assertions.
\end{proof}

\begin{lem}\label{lem:reflect}
Under the hypotheses of Theorem~\ref{th:main}, let $0\le s\le\Delta$
be an integer and put $r=\min(s,\Delta-s)$. Then \eqref{eq:shift}
holds if and only if
\begin{equation}\label{eq:reflect}
               p_c(u+r)\ge p_b(u)\qquad(0\le u\le D_b/2).
\end{equation}
If one shift works, so does every shift of the same parity between
it and its reflection in $\Delta/2$.
\end{lem}
\begin{proof}
Necessity follows by comparing at $u+s$ if $s=r$, and at
$D_b-u+s$ otherwise, using symmetry. For sufficiency fix
$0\le i\le D_b$ and let
\[
 u=\min(i,D_b-i),\qquad
 v=\min\{i+s,(D_b-i)+(\Delta-s)\}.
\]
The two arguments defining $v$ sum to $D_c$ and are each at
least $u+r$, so $u+r\le v\le D_c/2$. Since $D_b$ and $\Delta$ are even,
$v\equiv u+r\pmod2$. Lemma~\ref{lem:fixed} gives
\[
 p_c(i+s)=p_c(v)\ge p_c(u+r)\ge p_b(u)=p_b(i).
\]
Outside the shifted range only coefficients of $P_{\lambda,c}$
occur. If $r+2\le\Delta/2$, then $u+r+2\le D_c/2$. Replacing $r$
by $r+2$ can therefore only increase the left side of
\eqref{eq:reflect}. Iteration gives the last assertion.
\end{proof}

\subsection{From local comparisons to arbitrary shifts}
\begin{proof}[Proof of Theorem~\ref{th:main} assuming Theorem~\ref{th:local}]
For $0\le u\le D_b/2$ we have $u+1\le N_b\le N_t$ for $t\ge b$,
and $N_b\le M_b$ since $a\ge2$.
Iteration at degree $u$ gives $p_c(u)\ge p_b(u)$.
For a nonrectangular $\lambda$, apply the unit shift once, then
iterate at degree $u+1$ to obtain
\[
          p_c(u+1)\ge p_{b+1}(u+1)\ge p_b(u).
\]
Since $\Delta$ is positive and even, Lemma~\ref{lem:reflect}
at $s=0$ gives all even shifts. For nonrectangular $\lambda$ the
same lemma at $s=1$ supplies the odd shifts.

Suppose $\ell(\lambda)\le b$. Write
$\nu=\sum_i(i-1)\lambda_i$ and let $r(\lambda)$ count the removable
corners. Cancelling the factor at $(1,1)$ in the hook-content formula \cite[Ch.~I, \S3]{Mac} gives
\begin{equation}\label{eq:hook}
 q^{-\nu}P_{\lambda,t}=
 \frac{1-q}{\prod_{x\in\lambda}(1-q^{h(x)})}
 \prod_{\substack{(i,j)\in\lambda\\(i,j)\ne(1,1)}}(1-q^{t+j-i})
 \qquad(t\ge\ell(\lambda)),
\end{equation}
where $h(x)$ is the hook length of $x$. The constant term is one.
The lowest and highest exponents at either endpoint are therefore
$\nu$ and $D_t-\nu$. This excludes $s<0$ and $s>\Delta$.

At $t=c$ every exponent in the last product is at least
$c+1-\ell(\lambda)\ge2$. The hooks of length one are exactly the
removable corners, so
\begin{equation}\label{eq:corner}
 [q^{\nu+1}](P_{\lambda,c}-qP_{\lambda,b})=r(\lambda)-2.
\end{equation}
For a rectangle this is $-1$. By Lemma~\ref{lem:reflect}, the shift $\Delta-1$ fails as well.
\end{proof}

For comparison, when $\ell(\lambda)\le b$ the first nonzero
coefficient of $P_{\lambda,c}-P_{\lambda,b}$ is $1$.
It occurs at degree $\nu+b+1-\ell(\lambda)$ if $\ell(\lambda)\ge2$,
and at degree $b+1$ for a row. Indeed the least content among the
remaining cells in \eqref{eq:hook} occurs only at $(\ell(\lambda),1)$
in the first case and at $(1,2)$ in the second.

\subsection{A direct proof for a single row}
For a row we can bypass Theorem~\ref{th:local}. Since $P_{(a),t}=\qbin{a+t-1}{a-1}/[a]_q$,
the $q$-Pascal recurrence gives
\begin{equation}\label{eq:pascal}
 P_{(a),t+1}-P_{(a),t}
 =\frac{1}{[a]_q}\left(\qbin{a+t}{a-1}-\qbin{a+t-1}{a-1}\right)
 =\frac{q^{t+1}}{[a]_q}\qbin{a+t-1}{a-2}.
\end{equation}
The last Gaussian polynomial is symmetric and unimodal of degree
$(a-2)(t+1)$. Its product with $1-q$ has nonnegative coefficients
through half that degree. Using $1/[a]_q=(1-q)/(1-q^a)$ in
\eqref{eq:pascal} gives nonnegativity through
$\floor{a(t+1)/2}$. Summing over $b\le t<c$ covers the entire
range $0\le u\le D_b/2$ in \eqref{eq:reflect} for $r=0$.
Lemma~\ref{lem:reflect} now gives every even shift for a single row.
For the history of parity unimodality in this case, see Xin and
Zhong \cite{XZ} and Stucky \cite[\S2]{Stucky}.

\section{Words with marked zeros}\label{sec:words}

We prove Theorem~\ref{th:local}(1) simultaneously for all shapes of
size $a$. Multiplication by $[a]_q$ makes it possible to realize the
difference between consecutive alphabet sizes as a graded character.

We work over $\CC$. Write $\ch_q U=\sum_d q^d\ch U_d$ for the graded
Frobenius characteristic of an $\Sa$-module, in the alphabet $Y$.
Let $W_t$ have basis the words $w=(w_1,\ldots,w_a)$ with
$0\le w_i<t$. Grade a word by $|w|=\sum_i w_i$, and let $\Sa$
permute the positions. The orbit of a word with multiplicities
$m_0,\ldots,m_{t-1}$ has characteristic $\prod_i h_{m_i}(Y)$,
by induction from its stabilizer. Summing with the degree weights gives
\[
       \ch_q W_t=h_a[X_tY],\qquad
       \FF_t:=[a]_q\PS_t=\frac{1-q^a}{1-q^t}\ch_q W_t .
\]

For a word $w$ on $\{0,\ldots,t-1\}$ of length $a$ put
$Z(w)=\{r:w_r=0\}$. For $0\le i\le j<a$, let $U_{j,i}(t)$ have basis
\[
 (w,S),\qquad |Z(w)|\ge j+1,\qquad S\subseteq Z(w),\qquad |S|=i .
\]
A mark contributes no degree. The group permutes the positions and
the marks together. For fixed $t$ we omit the argument and put
\[
 K_j=\ker\bigl(U_{j,j}\longrightarrow U_{j,0}\bigr),
 \qquad (w,S)\longmapsto(w,\varnothing).
\]
The map is onto since each word in the target has at least $j+1$ zeros.

\begin{prop}\label{prop:words}
For every $t\ge1$,
\begin{equation}\label{eq:words}
 \FF_{t+1}-\FF_t
   =\sum_{j=1}^{a-1}q^{tj}
       \left(\ch_q K_j+\sum_{i=0}^{j-1}q^{j-i}\ch_q U_{j,i}\right).
\end{equation}
\end{prop}
\begin{proof}
Adding one to every letter changes the alphabet from
$\{0,\ldots,t-1\}$ to $\{1,\ldots,t\}$ and raises the degree by $a$.
In $(1-q^a)\ch_q W_t$ the words on $\{1,\ldots,t-1\}$ cancel.
Pair each remaining word on the first alphabet with the word obtained
by replacing all its zeros by $t$. This is an equivariant bijection
onto the remaining words on the second alphabet. On words with exactly
$\ell$ zeros, its degree shift is $t\ell$. Dividing by $1-q^t$ gives
$1+q^t+\cdots+q^{t(\ell-1)}$, so
\begin{equation}\label{eq:wordF}
            \FF_t=\sum_{j=0}^{a-1}q^{tj}\ch_q U_{j,0}(t).
\end{equation}

Now use \eqref{eq:wordF} at $t+1$. In the summand indexed by $k$,
replace every letter $t$ by a marked zero. If there are $i$ such
letters, the new word has at least $k+i+1$ zeros. Put $j=k+i$.
We obtain a basis element of $U_{j,i}(t)$, and replacing the marked
zeros by $t$ recovers the original word and index $k=j-i$.
Replacing the $i$ letters lowers the degree by $ti$. To recover
the original weight, including the factor $q^{(t+1)k}$, we multiply
by $q^{ti+(t+1)k}=q^{tj+j-i}$. Consequently
\[
      \FF_{t+1}=\sum_{j=0}^{a-1}q^{tj}
              \sum_{i=0}^j q^{j-i}\ch_q U_{j,i}(t).
\]
Subtract \eqref{eq:wordF}. The $j=0$ terms cancel, and for $j>0$
the difference at $i=j$ is the characteristic of $K_j$.
\end{proof}

We need first differences of the characters in \eqref{eq:words}
because division by $[a]_q$ multiplies by $(1-q)/(1-q^a)$.
Define
\[
 L(w,S)=\sum_{r:w_r>0}w_r(w-\mathbf e_r,S),
\]
where $\mathbf e_r$ is the $r$th coordinate vector. This operator
preserves every existing zero, commutes with the group action, and
commutes with forgetting marks. It therefore restricts to $K_j$.

\begin{lem}\label{lem:onto}
For $U=U_{j,i}$ or $K_j$, the map $L:U_d\to U_{d-1}$ is onto for
\[
                 1\le d\le\ceil{\frac{(a-j-1)(t-1)}2}.
\]
On $W_t$ without any zero constraint it is onto for
$1\le d\le\ceil{a(t-1)/2}$.
\end{lem}
\begin{proof}
For $n$ free positions, send the letter $k$ to $u^{t-1-k}v^k$ in
$\Sym^{t-1}\CC^2$. On the $n$-fold tensor product, $L$ is the sum of
the operators $u\partial_v$. A tensor of degree $d$ has weight
$B-2d$, where $B=n(t-1)$. For $d\le\ceil{B/2}$ the target weight
$B-2d+2$ is positive. Every irreducible $\slie$-string containing
that weight contains the weight two less, and the raising map between
them is nonzero. This includes the step from weight $-1$ to weight
$1$ when $B$ is odd. Taking $n=a$ proves the claim for $W_t$.

For $U_{j,i}$, fix $j+1$ zero positions $T$ and an $i$-subset
$S\subseteq T$ of marks. The other $n=a-j-1$ positions give a
graded $L$-stable copy of the tensor product just considered.
Every basis element occurs in some such copy.

For $K_j$, fix a word $w$. The coefficients on all markings of $w$
sum to zero in the kernel, so differences of markings span this
part of the kernel. Any two $j$-subsets of $Z(w)$ are joined by a
sequence of single exchanges. For a single exchange $S,S'$ their
union $T$ has size $j+1$. As $w$ varies outside $T$, the differences
$(w,S)-(w,S')$ form another copy of the same tensor product.
These copies span $K_j$ degree by degree. In both cases, write a
target vector as a sum of vectors in the copies and lift each summand
separately. The copies need not form a direct sum.
\end{proof}

\begin{proof}[Proof of Theorem~\ref{th:local}(1)]
An equivariant surjection $U_d\to U_{d-1}$ makes
$\ch U_d-\ch U_{d-1}$ the characteristic of its kernel. At degree zero
we take $U_{-1}=0$. For a term of \eqref{eq:words} with shift
$\sigma=tj+j-i$ (taking $i=j$ for $K_j$), Lemma~\ref{lem:onto}
therefore gives Schur-positive first differences through degree
$\sigma+\ceil{(a-j-1)(t-1)/2}$. This is at least $N_t$, since
\[
 \sigma+\frac{(a-j-1)(t-1)}2
   =\frac{a(t-1)}2+1+\frac{(j-1)(t+1)}2+j-i .
\]
Finally,
\[
 \PS_{t+1}-\PS_t=
     \left(\sum_{k\ge0}q^{ak}\right)(1-q)(\FF_{t+1}-\FF_t).
\]
A coefficient of degree at most $N_t$ uses only first differences
in the proved range. Taking the coefficient of $s_\lambda(Y)$
gives the assertion.
\end{proof}

\section{A linear matrix from the branching rule}\label{sec:matrix}

We now fix $\lambda$ and prove Theorem~\ref{th:local}(2).
A comparison of two kernels of $L$ will supply the unit shift.

Identify $W_t$ with the subspace of $\CC[z_1,\ldots,z_a]$ spanned by
$z^w=\prod_r z_r^{w_r}$ with $w_r<t$ for all $r$. Then
$L=\sum_r\partial_{z_r}$. With $E=S^\lambda$, set
\[
 C_t=(W_t\otimes E)^{\Sa},\qquad
 V_t(d)=\ker(L:C_{t,d}\to C_{t,d-1}),
\]
where $C_{t,d}$ denotes degree $d$, and negative degrees are zero.
Since $E$ is self-dual, $C_t$ is the multiplicity space
$\operatorname{Hom}_{\Sa}(E,W_t)$. Its Hilbert series is
$s_\lambda(X_t)$ by \eqref{eq:cauchy} and the formula for $\ch_q W_t$.
Write
\begin{equation}\label{eq:k}
 k_t(d)=[q^d](1-q)s_\lambda(X_t)
       =p_t(d)-p_t(d-t).
\end{equation}
By rank-nullity, $k_t(d)\le\dim V_t(d)$ at every degree. In fact
\begin{equation}\label{eq:ker}
           k_t(d)=\dim V_t(d)
           \qquad (0\le d\le\ceil{a(t-1)/2}).
\end{equation}
Indeed, tensor the surjection of Lemma~\ref{lem:onto} with $E$ and
average a preimage over $\Sa$ to get an invariant preimage.
At degree zero the target is zero.

\begin{lem}\label{lem:matrix}
If $\lambda$ is not a rectangle, there is an $\Sa$-invariant
element $A(z)$ of $\CC[z_1,\ldots,z_a]\otimes\End(E)$, homogeneous
of degree one, with $LA=0$ and $\det A\ne0$.
Here $\Sa$ acts by permuting the variables and by conjugation on
$\End(E)$.
\end{lem}
\begin{proof}
On restriction to the subgroup fixing $a$, the branching rule gives
a multiplicity-free decomposition of $E$ indexed by the removable
corners of $\lambda$. There are at least two summands. Let $B$ be
the equivariant projection onto one of them and put
\[
       \rho=\frac{\tr B}{\dim E},\qquad A_a=B-\rho I .
\]
The matrix $A_a$ is traceless and invertible, since $0<\rho<1$
and its eigenvalues are $1-\rho$ and $-\rho$.

For $\sigma(a)=r$ set $A_r=\sigma A_a\sigma^{-1}$, using the action
on $E$. Any two choices of $\sigma$ differ on the right by an element
fixing $a$, so $A_r$ is well defined. The sum $\sum_r A_r$ commutes
with $\Sa$ and has trace zero. By Schur's lemma it vanishes.
Thus $A(z)=\sum_r z_r A_r$ is invariant and $LA=0$.
Evaluation at $\mathbf e_a$ gives the invertible matrix $A_a$.
\end{proof}

For later use, let $A$ be any invariant polynomial matrix
homogeneous of total degree $h$ and of degree at most $e$ in
each variable. If $LA=0$ and $\det A$ is a nonzero polynomial,
multiplication by $A$ gives injections
\begin{equation}\label{eq:mult}
          C_{t,i}\hookrightarrow C_{t+e,i+h},
          \qquad V_t(i)\hookrightarrow V_{t+e}(i+h).
\end{equation}
The variable bounds give the first target, and the product rule gives
the second. For injectivity we work in the ordinary polynomial ring, where
$Af=0$ implies $(\det A)f=0$ by the adjugate identity, hence $f=0$.
It follows from \eqref{eq:ker} that
\begin{equation}\label{eq:multineq}
 k_{t+e}(i+h)=\dim V_{t+e}(i+h)\ge\dim V_t(i)\ge k_t(i)
 \quad\text{if }i\ge0,\quad i+h\le\ceil{a(t+e-1)/2}.
\end{equation}
Only the target needs to be in the surjectivity range.

\begin{proof}[Proof of Theorem~\ref{th:local}(2)]
Let $1\le d\le M_t$. Use Lemma~\ref{lem:matrix} and
\eqref{eq:multineq} with $e=h=1$ and $i=d-1$.
Subtracting the two instances of \eqref{eq:k} gives
\begin{align}\label{eq:bridge}
 p_{t+1}(d)-p_t(d-1)
  &= k_{t+1}(d)-k_t(d-1)\notag\\
  &\quad +p_{t+1}(d-t-1)-p_t(d-t-1).
\end{align}
The first difference is nonnegative since $d\le\ceil{at/2}$.
The second is zero for $d-t-1<0$ and otherwise nonnegative by
part (1), since $d-t-1\le N_t$. At $d=0$ the assertion follows
from the constant term of $s_\lambda(X_{t+1})$.
\end{proof}

\begin{ex}
For $\lambda=(4,2)$ and $(b,c)=(5,7)$ we have $D_b=20$ and
$D_c=30$. The following coefficients, obtained from \eqref{eq:hook},
show the two steps in the comparison for the shift $1$.
\begin{center}
\begin{tabular}{@{}lrrrrrrrrr@{}}
\toprule
$i$&2&3&4&5&6&7&8&9&10\\\midrule
$p_5(i)$&1&1&3&3&6&6&9&8&10\\
$p_6(i+1)$&1&3&3&7&7&12&11&17&14\\
$p_7(i+1)$&1&3&3&7&8&13&14&20&21\\
\bottomrule
\end{tabular}
\end{center}
Even before the midpoint, $p_5(8)>p_5(9)$.
At the intermediate size, $p_6(21)=-3$, whereas the comparison
uses only degrees up to $11$.
\end{ex}

\section{Odd shifts for rectangles}\label{sec:rect}

For $\Delta\ge6$, Lemma~\ref{lem:reflect} reduces all odd shifts
in $[3,\Delta-3]$ to the shift $3$. For $a=2$ and odd $t$ we have
$P_{(2),t}=1+q^2+\cdots+q^{t-1}$, so every odd shift fails for this row.
For the families below we obtain the shift $3$ from cubics
in the kernel of $L$. We retain the notation $E=S^\lambda$ of
Section~\ref{sec:matrix}. For a related use of cubic semi-invariants to bound
Gaussian first differences see Prellberg \cite{Prellberg}.

\begin{thm}\label{th:rect}
Under the hypotheses of Theorem~\ref{th:main}, let
$\lambda=(m^\ell)$ with $\ell\le b$. If either
\textup{(i)} $a\ge3$ and $c-b\ge3$, or
\textup{(ii)} $\min(m,\ell)\ge3$, then the shifts satisfying
\eqref{eq:shift} are exactly
\[
             \{0,1,\ldots,\Delta\}\setminus\{1,\Delta-1\}.
\]
\end{thm}

\begin{lem}\label{lem:cubic}
Under the hypotheses of Theorem~\ref{th:main}, suppose $\Delta\ge6$.
Let $e\in\{1,3\}$ with $e\le c-b$.
If there is a homogeneous invariant cubic matrix $A(z)$ on $E$
of degree at most $e$ in each variable, with $LA=0$ and
$\det A\ne0$, then \eqref{eq:shift} holds for $s=3$.
\end{lem}
\begin{proof}
Set $t=c-e$. For $0\le u\le D_b/2$ we have
$u+3\le D_c/2\le\ceil{a(c-1)/2}$, so
\eqref{eq:multineq} yields $k_c(u+3)\ge k_t(u)$.
Equation~\eqref{eq:k} gives
\[
 p_c(u+3)-p_t(u)
 = k_c(u+3)-k_t(u)+p_c(u-t+3-e)-p_t(u-t).
\]
If $u<t$, the last difference is nonnegative by
Lemma~\ref{lem:fixed} at $c$. Otherwise, $3-e$ is even and
$u-t+3-e\le D_c/2$, so
\[
 p_c(u-t+3-e)\ge p_c(u-t)\ge p_t(u-t).
\]
Here the second inequality follows by iterating
Theorem~\ref{th:local}(1), since $u-t\le u\le N_b$ and $t\ge b$.
The same iteration gives $p_t(u)\ge p_b(u)$. Apply
Lemma~\ref{lem:reflect} with $r=3$.
\end{proof}

\begin{proof}[Proof of Theorem~\ref{th:rect}]
Either hypothesis gives $\Delta\ge6$.
In case (i) put $\bar z=(z_1+\cdots+z_a)/a$ and take
\[
                 A(z)=\left(\sum_{i=1}^a(z_i-\bar z)^3\right)I_E .
\]
This matrix is invariant under permutations and simultaneous
translation of the variables. Thus $LA=0$. At $\mathbf e_a$ the
scalar is $(a-1)(a-2)/a^2\ne0$. Lemma~\ref{lem:cubic} applies with
$e=3$.

In case (ii) we construct a cubic of degree at most one in each variable. For a set $T\subseteq\{1,\ldots,a\}$ of size $k=2$ or
$3$, the restriction of $E$ to
$\mathfrak S_{T^c}\times\mathfrak S_T$ is
\begin{equation}\label{eq:rectangleLR}
          \bigoplus_{\mu\vdash k} S^{\mu^c}\boxtimes S^\mu,
 \qquad \mu^c=(m-\mu_\ell,\ldots,m-\mu_1).
\end{equation}
Here $\mu$ is padded by zeros, and zero parts of $\mu^c$ are dropped.
All these $\mu$ fit in the rectangle. By the Littlewood--Richardson
rule a summand indexed by $(\eta,\mu)$ can occur only if
$\eta\subseteq(m^\ell)$. For such $\eta$ its multiplicity is
\[
 \dim\operatorname{Hom}_{\mathrm{GL}_\ell}
           (\mathbf S_\eta\otimes \mathbf S_\mu,\det^m)
 =\dim\operatorname{Hom}_{\mathrm{GL}_\ell}
           (\mathbf S_\eta,\det^m\otimes \mathbf S_\mu^*),
\]
where $\mathbf S_\eta$ denotes the irreducible polynomial module of highest
weight $\eta$. The last target is irreducible of highest weight
$\mu^c$, so the dimension is $1$ for $\eta=\mu^c$ and $0$ otherwise.
This proves \eqref{eq:rectangleLR}.

For $|T|=3$ write $f_\mu=\dim S^{\mu^c}$.
Define $A_T$ to act on the summand of \eqref{eq:rectangleLR}
indexed by $\mu$ by the indicated scalar.
\[
\begin{array}{c|ccc}
 \mu &(3)&(2,1)&(1,1,1)\\ \hline
 A_T &-f_{(2,1)}/f_{(3)}& 1 &-f_{(2,1)}/f_{(1,1,1)} .
\end{array}
\]
All three scalars are nonzero. Since the summands are canonical
isotypic components, $\sigma A_T\sigma^{-1}=A_{\sigma T}$.

Fix a two-element set $U$ and put $B_U=\sum_{T\supset U,\ |T|=3}A_T$.
This sum commutes with the setwise stabilizer of $U$.
By \eqref{eq:rectangleLR} for $k=2$ the two eigenspaces of the
transposition on $U$ are irreducible for that stabilizer.
Consequently $B_U$ is scalar on each. Each $A_T$ with $T\supset U$
commutes with the transposition, so its traces on the two eigenspaces
are defined. The standard representation of $\mathfrak S_T$ restricts to the sum
of the trivial and sign representations of $\mathfrak S_U$.
Hence the traces of $A_T$ on the two eigenspaces are respectively
\[
          -f_{(2,1)}+f_{(2,1)}=0,\qquad
           f_{(2,1)}-f_{(2,1)}=0.
\]
Adding over $T$ gives trace zero on each eigenspace for $B_U$.
Both eigenspaces are nonzero by \eqref{eq:rectangleLR}, so the two
scalars vanish and $B_U=0$. Now set
\[
     A(z)=\sum_{|T|=3}z_T A_T,\qquad z_T=\prod_{j\in T}z_j .
\]
This is invariant, $LA=\sum_{|U|=2}z_U B_U=0$, and
$A(\mathbf1_T)=A_T$ is invertible at the indicator vector of any
triple. Lemma~\ref{lem:cubic} applies with $e=1$.

Thus $s=3$ satisfies \eqref{eq:shift} in both cases. Lemma~\ref{lem:reflect} gives
all odd shifts from $3$ to $\Delta-3$. Theorem~\ref{th:main}
supplies the even shifts and excludes the remaining integers.
\end{proof}

When $c-b\le2$ and one side of the rectangle has length at most two,
the answer can vary. For $\lambda=(2,2)$ and $(b,c)=(3,5)$ the
shift $3$ works since $q^3 P_{\lambda,3}=q^5+q^7$ and both terms occur
in $P_{\lambda,5}$. For $\lambda=(7)$ and $(b,c)=(1,2)$ the same
shift fails since $P_{(7),2}=1+q^2+q^4+q^6$. Both examples have
$\Delta=6$. Our argument does not determine the least successful odd shift
for all rectangles in this range.

\section{Schur-positive sums and hooks}\label{sec:apps}

Under the hypotheses on $a,b,c$ in Theorem~\ref{th:main}, let $f=\sum_{\lambda\vdash a}
m_\lambda s_\lambda$ with $m_\lambda\in\NN$. Summation gives
\[
               \frac{f(X_c)}{[c]_q}-q^s\frac{f(X_b)}{[b]_q}
                    \in\NN[q]
\]
for the even shifts of Theorem~\ref{th:main}. All shifts in
$[0,\Delta]$ are allowed if every rectangle in the support has more
than $b$ rows. For a skew Schur function the Littlewood--Richardson rule
determines the support.
The next example shows why the support condition is only sufficient.
The contribution of a second hook can compensate for the failure of
the unit shift for a row or a column.

Write $[n]_q!=\prod_{i=1}^n[i]_q$, with $[0]_q!=1$, and take a
Gaussian coefficient to be zero outside its usual range.
For $0\le j<a$, the hook-content formula gives
\begin{equation}\label{eq:hooks}
 P_{(a-j,1^j),t}=q^{\binom{j+1}{2}}H_{t,j},\qquad
 H_{t,j}=\frac1{[a]_q}\qbin{t-1}{j}\qbin{t+a-j-1}{a-j-1}.
\end{equation}
For $\gcd(a,t)=1$ the left side is the type $A_{a-1}$
$q$-Kirkman number in \cite[\S10, following (10.1)]{RSS}
with $(n,p,r)=(a,t,j)$, after cancelling $q$-factorials. See also the hook example
following \cite[Theorem 3.6]{GORS}, in centered degrees.
Put $H_{t,-1}=H_{t,a}=0$.

\begin{cor}\label{cor:schroeder}
With $a,b,c,\Delta$ as in Theorem~\ref{th:main}, fix
$0\le k\le\min(a,b)$ and let
\[
 R_{t,k}=\frac{[a+t-k-1]_q!}{[k]_q![a-k]_q![t-k]_q!},
       \qquad t=b,c.
\]
Then $R_{c,k}-q^sR_{b,k}\in\NN[q]$ for every even integer
$s\in[0,\Delta]$. This holds for every integer in that interval
if and only if $1\le k\le\min(a-1,b)$.
\end{cor}
\begin{proof}
The rational Schr\"oder polynomial has the two-hook expansion
\begin{equation}\label{eq:twohooks}
              R_{t,k}=H_{t,k-1}+q^kH_{t,k}.
\end{equation}
For $1\le k<a$, multiplication by $q^{\binom{k}{2}}$ turns the
right side into $P_{(a-k+1,1^{k-1}),t}+P_{(a-k,1^k),t}$.
See Stucky \cite[Proposition 2.2]{Stucky} for the product
formula when $a<t$.
For the full range here, dividing the two terms on the right by
$R_{t,k}$ gives numerators $[k]_q[a+t-k]_q$ and
$q^k[a-k]_q[t-k]_q$ over the common denominator $[a]_q[t]_q$.
The two ratios sum to one by $[u+v]_q=[u]_q+q^u[v]_q$.
With $[0]_q=0$ these ratios also hold when a term vanishes.

Cancelling the common power of $q$ in \eqref{eq:hooks} gives
the even shifts for both summands, and all shifts if $2\le k\le a-2$.
At $k=1$ and, when allowed, $k=a-1$, we have
\[
          R_{t,1}=\qbin{a+t-2}{a-1},\qquad
          R_{t,a-1}=\qbin{t}{a-1}.
\]
These count partitions in rectangles of height $a-1$ and respective
widths $t-1$ and $t-a+1$. Fix a partition $\eta$ of $s$ in the
$(a-1)\times(c-b)$ rectangle, obtained for instance by filling
successive rows. Pad with zeros to height $a-1$. Componentwise
addition of $\eta$ embeds the partitions for $b$ in those for $c$
and increases size by $s$. Finally $k=0$ and, if allowed, $k=a$
leave only the row and the column, respectively. Their unit shifts
fail by \eqref{eq:corner}.
\end{proof}

\section{Mixed shifts for rectangular Catalan symmetric functions}\label{sec:shuffle}
\subsection{The inclusion for two gradings}

Use $q,v$ for the two grading variables. Write $F\succeq_{\mathrm{Schur}} G$ if
$F-G$ has Schur coefficients in $\NN[q,v]$.

Fix $a\ge2$. For a positive integer $m$, consider the highest
south-east lattice path weakly below the segment from $(0,a)$ to
$(m,0)$. Let $b_{x+1}$ count its south steps at abscissa $x$ for
$0\le x\le m$, so $b_{m+1}=0$. In the notation of
\cite[Corollary 3.7.3]{BHMPS}, put
\[
       \mathcal E_{m,a}(Y;q,v)=D_{\mathbf b}\cdot 1 .
\]
We identify this function with Bergeron's $e_{m,a}$
\cite[\S3]{Ber} after the proof, where we specify the commutator order.
The number of squares below this path is
\[
 \delta_m=\sum_{i=1}^{m-1}\floor{\frac{ai}{m}}
         =\frac{(a-1)(m-1)+\gcd(a,m)-1}{2}.
\]
Pair $i$ with $m-i$ and note that $m\mid ai$ for exactly
$\gcd(a,m)-1$ indices in the sum.

\begin{thm}\label{th:shuffle}
Let $a\ge2$ and $1\le b<c$ be integers, and put $R=\delta_c-\delta_b$.
No coprimality condition is required. For each integer $0\le j\le R$,
\begin{equation}\label{eq:mixed}
        \mathcal E_{c,a}\succeq_{\mathrm{Schur}} q^jv^{R-j}\mathcal E_{b,a}.
\end{equation}
\end{thm}

For $c=b+1$ and $j=R$, this is \cite[(14)]{Ber}, since the
area between the two staircases is $R$. Bergeron gave a path argument
for the specialization $v=1$ by appending a final east step
\cite[(15) and Proposition 4]{Ber}.
To keep both gradings, we change the upper path one square at a time.
For the geometry of such additions see Bergeron and Mazin
\cite[Lemma 4.2 and Corollary 4.1]{BM}.

\subsection{Adding one square}
\begin{proof}[Proof of Theorem~\ref{th:shuffle}]
Consider a line $y+px=H$ with $p>0$ irrational and $H>0$.
Let $n=\floor{H/p}$, and let $\delta$ be the highest path from
$(0,\floor H)$ to $(n,0)$ weakly below the line. Write $F(\delta)$
for $D_{\mathbf b}\cdot1$ with $\mathbf b$ its sequence of vertical
run lengths. In particular the function depends only on $\delta$.
The shuffle theorem \cite[Theorem 5.5.1]{BHMPS} gives
\begin{equation}\label{eq:line}
 F(\delta)
    =\sum_{\gamma} v^{\area_\delta(\gamma)}
       q^{\dinv_p(\gamma)}
       \omega\bigl(\mathcal G_{\nu(\gamma)}(Y;q^{-1})\bigr),
\end{equation}
where $\gamma$ ranges over paths with the same endpoints under the
line. Here $\area_\delta(\gamma)$ counts the squares between the paths,
$\dinv_p$ is the arm--leg statistic of \cite[Definition 5.4.1]{BHMPS},
and $\mathcal G$ is the LLT polynomial of a tuple of rows.
The involution $\omega$ in $Y$ sends $s_\lambda$ to
$s_{\lambda'}$.
We use two facts recalled in \cite[\S1.3(iii)--(iv)]{BHMPS}.
The LLT polynomials in this formula are Schur positive over $\NN[q]$,
and $F(\delta)$ is symmetric in $q,v$. In particular the Schur
coefficients of $F(\delta)$ are polynomials. Indeed \eqref{eq:line}
allows negative powers only in $q$, and symmetry rules these out.

Fix an irrational $H=a+\varepsilon$ with $0<\varepsilon<1/c$.
Decrease $p$ from $H/b$ to $H/c$. At $p=H/m$ for $m=b,c$,
\[
       \floor{H-px}=\floor{a(1-x/m)}\qquad(0\le x\le m,\ x\in\mathbb Z).
\]
Indeed, the distance from $a(1-x/m)$ to the next strictly larger
integer is at least $1/m$. Thus the functions at the two ends are $\mathcal E_{b,a}$
and $\mathcal E_{c,a}$.

Although the shuffle formula requires an irrational slope, its left
side is constant as long as the highest path stays fixed. This path
changes only when the line passes through a lattice point $(x,y)$ with $x>0$ and $y\ge0$. Each critical slope
$p_0=(H-y)/x$ is irrational, so no two points are crossed at once.
A crossing at $y=0$ appends a final east step and a zero
to $\mathbf b$. This leaves $F$ unchanged by
\cite[Lemma 3.6.2]{BHMPS}. We start with the point $(b,0)$
already included and count $(c,0)$ as the final crossing. At $y>0$ the highest path gains one
square. Indeed, the height of its east step ending at $x$ increases
by one, with all other heights unchanged. There are exactly $R$
changes of this kind.

For a change at positive height, let $\delta_-$ and $\delta_+$ be the two highest
paths. They can be realized by the parallel lines
$y+p_0x=H-\eta$ and $y+p_0x=H+\eta$ for sufficiently small $\eta>0$.
Indeed, for the finitely many other lattice points in
$[0,c]\times[0,a]$ the inequalities are strict at the crossing
and their signs persist under small perturbations. Neither axis
intercept is integral at this crossing, so the endpoints agree.
Every old path $\gamma$ remains admissible. Its area increases by
one and its $\dinv_{p_0}$ is unchanged, since the latter depends
only on the path and the slope.

We check the LLT factor as well. For either intercept $H'$ put
$d_x=\floor{H'-p_0x}$ and $\xi_x=H'-p_0x-d_x$.
In \cite[Definition 5.4.2]{BHMPS} a south step starting at $(x,y)$
corresponds to a box of content $d_x-y$ in the row for $x$.
In fact the first box in a run starting at height $y_0$ has
column $d_x-y_0+1$ in its one-row skew shape. With $\ell=n+1$, $\sigma$ in \cite[after (133)]{BHMPS} sends row index
$\ell-x$ in the reversed tuple to $\sigma(\ell-x)$, the rank of
$\xi_x$ in increasing order. The fractions are
distinct because $p_0$ is irrational.
The LLT definition adds to each integer content a small offset
proportional to the rank of its row. We may use $\xi_x$ itself as
the offset. For integer contents and distinct offsets in $[0,1)$, the
reading order is lexicographic in content and offset.
Two boxes in different rows attack if their contents agree, or if
their contents differ by one and the larger content has the smaller
offset. Both tests depend only on the order of the offsets.
This choice gives the adjusted content
\[
                  d_x-y+\xi_x=H'-p_0x-y .
\]
For this description of attacks by vertical distance, see also
\cite[Definitions 6.8--6.9 and the proof of Lemma 6.10]{CGHM}.
The ranks can change at the crossing, but all the adjusted contents
increase by $2\eta$ together. Identifying boxes by
their south steps preserves the order within each row, the reading
order and every attacking pair. Hence the tableau sum defining the
LLT polynomial is unchanged \cite[\S4.1, Definition 4.1.2]{BHMPS}.

It follows from \eqref{eq:line} that
$F(\delta_+)-vF(\delta_-)$ is the sum over the newly admitted paths.
This sum is Schur positive over $\NN[q^{\pm1},v]$, and the difference
on the left is polynomial. Thus $F(\delta_+)\succeq_{\mathrm{Schur}} v F(\delta_-)$.
Symmetry gives $F(\delta_+)\succeq_{\mathrm{Schur}} q F(\delta_-)$ as well.
Choose $q$ at $j$ of the $R$ changes and $v$ at the others.
Composing the inequalities proves \eqref{eq:mixed}.
If $R=0$, all changes append zeros and the functions agree.
\end{proof}

\subsection{Comparison of the operator conventions}
To identify the functions in \eqref{eq:mixed} with Bergeron's
$e_{m,a}$, we compare the two operator definitions before specializing
either grading. Work over $\mathbb Q(q,v)$ and write $(m,a)=d\mathbf r$ with
$\mathbf r=(r,s)$ primitive. Put $M=(1-q)(1-v)$, $z=(qv)^{-1}$ and
$\widehat M=(1-z)M$. For a primitive vector $\mathbf u$ write
$Z_{\mathbf u}=-M X^{\mathbf u}$ in the plethystic notation of
\cite{BHMPS}. By \cite[Corollary 3.7.3, (59)]{BHMPS},
\[
             \mathcal E_{m,a}=e_d[Z_{\mathbf r}]\cdot 1 .
\]
The trailing zero in $\mathbf b$ can be dropped here because
the operators are applied to $1$.

We write $[A,B]=AB-BA$ and use the commutator order in
\cite[(5.7)]{AIM}, with the larger slope first. Here
$Q_{1,0}=D_0$ and $Q_{0,1}$ is multiplication
by $e_1$. Since $D_0(1)=1$ and $D_0(e_1)=(1-M)e_1$, we obtain
$Q_{1,1}\cdot1=[e_1,D_0](1)/M=e_1$. This agrees with \cite[(6)]{Ber}
for $r=1$ and the seed $g_1=\pi_1=e_1$, since $\nabla e_1=e_1$.
The recursive display on p.~678 of \cite{Ber}, read with the determinant
printed there, reverses the bracket.

Put $T_{\mathbf u}=p_1[Z_{\mathbf u}]=-M p_1(X^{\mathbf u})$.
By \cite[Propositions 3.3.1 and 3.3.4]{BHMPS}, $T_{(1,0)}$ and
$T_{(0,1)}$ act as $Q_{1,0}$ and $Q_{0,1}$. Write $Q_{\mathbf u}=Q_{i,j}$ for $\mathbf u=(i,j)$.
For $h\ge1$ consider nonnegative integer vectors $\mathbf u,\mathbf w$ with
$\mathbf u+\mathbf w=h\mathbf r$ and $\det(\mathbf u,\mathbf w)=h$.
For example, choose $0\le i<r$ with $rj-si=1$ for an integer $j$.
Then $1\le j\le s$, and we can take
$\mathbf u=\mathbf r-(i,j)$ and $\mathbf w=h\mathbf r-\mathbf u$.
For every such split,
$\det(\mathbf u,\mathbf r)=\det(\mathbf r,\mathbf w)=1$, so both
vectors are primitive. The recursion for the indicated choice is
$Q_{hr,hs}=[Q_{\mathbf w},Q_{\mathbf u}]/M$. To compare the two
conventions, we prove for every such split that
\begin{equation}\label{eq:signnormal}
 \frac{[T_{\mathbf w},T_{\mathbf u}]}{M}
  =\frac{e_h[(1-z)Z_{\mathbf r}]}{1-z}
  =\pi_h[Z_{\mathbf r}],\qquad
 \pi_h=\sum_{i=0}^{h-1}(-z)^i s_{(i+1,1^{h-1-i})}.
\end{equation}

Indeed, the matrix with columns $\mathbf r,\mathbf w$ sends
$(h,-1),(0,1),(1,0)$ to $\mathbf u,\mathbf w,\mathbf r$.
Lift its action on angles by sending $0$ to the first-quadrant
argument of $\mathbf r$. The sector from $(h,-1)$ to $(0,1)$ maps
into the closed first quadrant, so no central factor occurs
\cite[(20)--(22)]{Delta}. Applying this lift to \cite[(25)]{Delta}
with $(a,b)=(0,h)$ gives
\[
 [p_1(X^{\mathbf u}),p_1(X^{\mathbf w})]
    =-\frac{e_h[-\widehat M X^{\mathbf r}]}{\widehat M}.
\]
Reversing the bracket cancels the minus sign. Since
$-\widehat M X^{\mathbf r}=(1-z)Z_{\mathbf r}$, the scalar remaining
after the rescaling is
\[
 \frac{(-M)^2}{M\widehat M}=\frac{1}{1-z}.
\]
This proves the first equality in \eqref{eq:signnormal}. For the
second, plethystic addition and $e_k[-zZ]=(-z)^k h_k[Z]$ give
\[
 e_h[(1-z)Z]=\sum_{k=0}^{h}(-z)^k h_k[Z]e_{h-k}[Z].
\]
By Pieri's rule only hooks occur. For $0\le i<h$, the hook
$(i+1,1^{h-1-i})$ occurs once at $k=i$ and once at $k=i+1$,
including the end cases. Its coefficient is therefore
$(-z)^i+(-z)^{i+1}=(1-z)(-z)^i$, as required.

Since $\pi_1=p_1$, induction on $r+s$ in the case $h=1$ identifies
$Q_{r,s}$ with $T_{\mathbf r}$. For every $h$ the two inputs are
primitive, so the recursion gives
$Q_{hr,hs}=\pi_h[Z_{\mathbf r}]$,
independently of the split. The $\pi_h$ generate the symmetric
functions. Indeed, at $z=1$ they become $(-1)^{h-1}p_h$
\cite[(B.17)]{AIM}, so the transition matrix from their products
to the power sums has nonzero determinant in each degree. Thus Bergeron's homomorphism
$\Theta_{r,s}$, determined by $\Theta_{r,s}(\pi_h)=Q_{hr,hs}$,
satisfies $\Theta_{r,s}(e_d)\cdot1=\mathcal E_{m,a}$
\cite[(5.18)]{AIM}.

\subsection{Specialization at coprime endpoints}
Suppose $d=\gcd(m,a)=1$. Garsia, Leven, Wallach and Xin
\cite[arXiv version, (I.3)--(I.5)]{GLWX} use the same bracket
order but take $Q_{0,1}$ to be multiplication by $-e_1$.
The second coordinates add in each commutator, so
$\mathcal E_{m,a}=(-1)^a Q^{\mathrm{GLWX}}_{m,a}\cdot1$.
We specialize only after forming the polynomial $\mathcal E_{m,a}$.
Corollary~1.2 of the arXiv version of \cite{GLWX}
(equivalently, Theorem~I.3, (I.15), with $k=1$) gives
\[
 q^{\delta_m}\mathcal E_{m,a}(Y;q,q^{-1})
       =\frac{e_a[X_mY]}{[m]_q}=\omega\PS_m(Y).
\]
The last equality is the dual Cauchy identity, with $\omega$
acting on $Y$ alone. See also
\cite[after (4.5.1) and in (4.5.5)]{Notes} for the coprime specialization.

When $\gcd(a,b)=\gcd(a,c)=1$ we have $R=\Delta/2$. Substitute $v=q^{-1}$
in the Schur-positive difference of Theorem~\ref{th:shuffle} and
multiply by $q^{\delta_c}$.
The exponent of the smaller term is
$\delta_c+j-(R-j)-\delta_b=2j$. We obtain
$\omega(\PS_c-q^{2j}\PS_b)$ with nonnegative Laurent coefficients
in the Schur basis. Both terms are polynomials by
Lemma~\ref{lem:fixed}. Applying $\omega$ proves
Theorem~\ref{th:main}(1).

\section*{Acknowledgements}
Yueming Zhong is partially supported by the National Natural Science Foundation of China (12401441).

\section*{Data availability}
No external data sets were used. All examples follow from the formulas in the paper.

\section*{Declaration of generative AI and AI-assisted technologies\\
in the manuscript preparation process}
The author used AI to explore proof strategies, write
code to check examples, search the literature, and revise
the manuscript. The author takes full responsibility for the proofs,
references and final text.

\begingroup
\small
\raggedright

\endgroup

\begin{thebibliography}{99}
\bibitem{Arm}
D. Armstrong, Lattice points and rational $q$-Catalan numbers,
Ann. Comb. (2026). \doiurl{10.1007/s00026-026-00819-9}.
\bibitem{Ber}
F. Bergeron, Open questions for operators related to rectangular
Catalan combinatorics, J. Combin. 8 (2017) 673--703.
\doiurl{10.4310/JOC.2017.v8.n4.a6}.
\bibitem{Notes}
F. Bergeron, Symmetric functions and rectangular Catalan combinatorics,
\arxiv{2112.09799}, 2021.
\bibitem{AIM}
F. Bergeron, Macdonald polynomials and operators and Catalan combinatorics,
\arxiv{2112.09800}, 2021.
\bibitem{BM}
F. Bergeron, M. Mazin, Combinatorics of triangular partitions,
Enumer. Combin. Appl. 3 (1) (2023) S2R1.
\doiurl{10.54550/ECA2023V3S1R1}.
\bibitem{BEG}
Y. Berest, P. Etingof, V. Ginzburg, Finite-dimensional representations
of rational Cherednik algebras, Int. Math. Res. Not. 19 (2003)
1053--1088. \doiurl{10.1155/S1073792803210205}.
\bibitem{BHMPS}
J. Blasiak, M. Haiman, J. Morse, A. Pun, G. H. Seelinger,
A shuffle theorem for paths under any line,
Forum Math. Pi 11 (2023) e5, 1--38. \doiurl{10.1017/fmp.2023.4}.
\bibitem{Delta}
J. Blasiak, M. Haiman, J. Morse, A. Pun, G. H. Seelinger,
A proof of the extended Delta conjecture,
Forum Math. Pi 11 (2023) e6, 1--28. \doiurl{10.1017/fmp.2023.3}.
\bibitem{CGHM}
C. Caprau, N. Gonz\'alez, M. Hogancamp, M. Mazin,
Khovanov--Rozansky homology of Coxeter knots and Schr\"oder polynomials
for paths under any line, \arxiv{2407.18123}, 2024.
\bibitem{GLWX}
A. Garsia, E. S. Leven, N. Wallach, G. Xin,
A new plethystic symmetric function operator and the rational
compositional shuffle conjecture at $t=1/q$,
J. Combin. Theory Ser. A 145 (2017) 57--100.
\doiurl{10.1016/j.jcta.2016.07.001}. \arxiv{1501.00631}.
\bibitem{GORS}
E. Gorsky, A. Oblomkov, J. Rasmussen, V. Shende,
Torus knots and the rational DAHA,
Duke Math. J. 163 (2014) 2709--2794.
\doiurl{10.1215/00127094-2827126}. \arxiv{1207.4523}.
\bibitem{Haiman}
M. D. Haiman, Conjectures on the quotient ring by diagonal invariants,
J. Algebraic Combin. 3 (1994) 17--76.
\doiurl{10.1023/A:1022450120589}.
\bibitem{IO}
Y. Ito, S. Okada, On the existence of generalized parking spaces for
complex reflection groups, \arxiv{1508.06846}, 2015.
\bibitem{Mac}
I. G. Macdonald, Symmetric Functions and Hall Polynomials,
2nd ed., Oxford University Press, Oxford, 1995.
\doiurl{10.1093/oso/9780198534891.001.0001}.
\bibitem{Prellberg}
T. Prellberg, A positivity conjecture of Prellberg and Stanton,
\arxiv{2610.26878}, 2026.
\bibitem{RS}
V. Reiner, D. Stanton, Unimodality of differences of specialized
Schur functions, J. Algebraic Combin. 7 (1998) 91--107.
\doiurl{10.1023/A:1008623312887}.
\bibitem{RSS}
V. Reiner, A. V. Shepler, E. Sommers,
Invariant theory for coincidental complex reflection groups,
Math. Z. 298 (2021) 787--820. \doiurl{10.1007/s00209-020-02592-8}.
\bibitem{Thesis}
E. N. Stucky, Cyclic Actions in Combinatorial Invariant Theory,
Ph.D. thesis, University of Minnesota, 2021.
\bibitem{Stucky}
E. N. Stucky, Parity-unimodality and a cyclic sieving phenomenon for
necklaces, SIAM J. Discrete Math. 35 (2021) 2049--2069.
\doiurl{10.1137/20M1370112}.
\bibitem{XZ}
G. Xin, Y. Zhong, On parity unimodality of $q$-Catalan polynomials,
Electron. J. Combin. 27 (1) (2020) P1.3.
\doiurl{10.37236/8870}.
\end{thebibliography}
\end{document}